\documentclass[11pt,a4paper]{article}
\usepackage[left=25mm,right=25mm,top=25mm,bottom=25mm,headheight=15pt]{geometry}
\usepackage[T1]{fontenc}
\usepackage[utf8]{inputenc}
\usepackage{lmodern}
\usepackage{amsmath,amssymb,amsthm}
\usepackage{mathtools}
\usepackage{enumitem}
\usepackage{array}
\usepackage{fancyhdr}
\usepackage[unicode,colorlinks=true,linkcolor=black,citecolor=blue,urlcolor=blue]{hyperref}
\numberwithin{equation}{section}
\newcommand{\Ric}{\operatorname{Ric}}
\newcommand{\dd}{\mathrm{d}}
\theoremstyle{plain}
\newtheorem{theorem}{Theorem}
\newtheorem{lemma}{Lemma}
\theoremstyle{remark}
\newtheorem{remark}{Remark}

\setlist{nosep}
\allowdisplaybreaks[2]
\hypersetup{pdftitle={A Liouville Theorem for the Fujita Equation on Complete Noncompact Manifolds with Nonnegative Ricci Curvature},pdfsubject={Liouville theorems for the Fujita equation, the full subcritical range and the construction of combination coefficients},pdfauthor={Tian Wu, Wenshuo Zhou}}
\title{A Liouville Theorem for the Fujita Equation\\ on Complete Noncompact Manifolds\\ with Nonnegative Ricci Curvature}
\author{Tian Wu \quad Wenshuo Zhou}
\date{}
\begin{document}
\maketitle
\vspace{-2.5em}

\begin{abstract}
We prove that, on complete noncompact Riemannian manifolds with nonnegative Ricci curvature,
the Fujita equation $\partial_tu-\Delta_g u=u^p$ has no positive classical solution
on $M\times\mathbb R$ when $p>1$ and $n+2-(n-2)p>0$; in other words, all $p>1$ are covered when
$n=2$, and the whole range $1<p<(n+2)/(n-2)$ is covered when $n\ge3$.
Compared with Quittner's theorem in Euclidean space and with the partial exponent ranges already
available on general manifolds, we impose no assumption that the solution be globally bounded,
monotone in time, or of finite spatial energy.
The proof is based on divergence identities with combination coefficients, on the control of the
time cross terms, and on space-time truncated integrals;
an appendix gives a symbolic verification of the positivity of a spatial matrix, and the
accompanying code gives a term-by-term exact check.
\end{abstract}

\section*{Introduction}
The solutions discussed in this paper are defined on the whole space-time $M\times\mathbb R$.
Following the terminology of \cite{ChenDuMa2023}, a solution defined on $M\times(-\infty,T)$ is
called ancient, a solution defined on $M\times(T,+\infty)$ is called eternal, and a solution defined
on the whole of $M\times\mathbb R$ is called entire.
The object of the present paper is the last one; below we call it an entire solution, and when
comparing with other references we always specify its time domain.
The equation studied here, $\partial_tu-\Delta_gu=u^p$, is the semilinear heat equation known as
the Fujita equation (also called the parabolic Lane--Emden equation in the literature); below we
shall call it the Fujita equation.
We denote the Sobolev index by
\[
p_S(n)=
\begin{cases}
+\infty, & n\le2,\\[2pt]
\dfrac{n+2}{n-2}, & n\ge3.
\end{cases}
\]

\paragraph{Euclidean space.}
In Theorem~1 of \cite{Quittner2021}, Quittner proved that for $1<p<p_S(n)$ the equation
$u_t-\Delta u=u^p$ has no positive classical solution on $\mathbb R^n\times\mathbb R$.
That theorem assumes neither global boundedness nor time monotonicity of the solution, so the
Euclidean case is settled and cannot be presented as a new result of this paper.
A word on notation is in order: we keep the form $\partial_tu-\Delta_gu=u^p$ of \eqref{eq:1.1},
whereas the references we compare with mostly write $u_t=\Delta u+u^p$; the two expressions differ
only by moving one term to the other side and are therefore completely equivalent, so the
nonexistence of entire solutions is one and the same statement in both notations.

\paragraph{Manifolds with nonnegative Ricci curvature.}
For instance, Castorina, Catino and Mantegazza discuss in Remark~1.2 of \cite{CCM2022} the case of
general eternal solutions (defined on $M\times\mathbb R$ in that paper) for $n\ge3$ and
\[
1<p<p_B(n):=\frac{n(n+2)}{(n-1)^2}.
\]
On the other hand, Theorem~1.1 of that paper covers the full range $1<p<p_S(n)$, but it requires
$n\ge5$ and assumes that the classical solution defined on $M\times\mathbb R$ is globally
bounded and satisfies $u_t\ge0$.
These hypotheses are not the same as those of the theorem below.
Unlike the integral-identity method used here, Castorina--Mantegazza--Sciunzi \cite{CMS2019} and
Castorina--Catino--Mantegazza \cite{CMSemilinear2023} study the relevant equations by means of
Li--Yau type gradient estimates.

The recent work of Song and Wu \cite{SongWu2026} studies gradient estimates and Liouville theorems
for semilinear parabolic equations with variable coefficients; their Corollary~1.8 gives, in the
constant-coefficient case and on complete noncompact manifolds with nonnegative Ricci curvature,
$n\ge3$, the nonexistence of positive eternal solutions in the sense of that paper, that is, of
positive entire solutions on $M\times\mathbb R$, for $1<p<p_D(n)$, where
\[
p_D(n)=\frac{n+2+\sqrt{n^2+8n}}{2(n-1)}.
\]
That paper still lists the full subcritical problem as open; $p_D$ is merely the range of
applicability of its gradient estimate.
On the same exponent interval, Chen, Du and Ma \cite{ChenDuMa2023} use Li--Yau type gradient
estimates to obtain the nonexistence of nonnegative entire solutions, with exponent bound
\[
p_*(n)=\frac{n+2+\sqrt{n^2+8n}}{2(n-1)}\qquad(n\ge2),
\]
their conclusion holds on manifolds with nonnegative Ricci curvature, but the mechanism of the proof
is different from ours, and the authors explicitly point out that their method allows a negative
lower bound for the Ricci curvature.

\paragraph{The elliptic case.}
In contrast with the parabolic case, the elliptic side has long been complete on general manifolds.
In Theorem~1.2 of \cite{GidasSpruck1981}, Gidas and Spruck already proved that on a complete
$n$-dimensional Riemannian manifold with nonnegative Ricci curvature and for
$1<\alpha<\frac{n+2}{n-2}$, the equation $-\Delta u=u^\alpha$ has no positive solution;
He, Sun and Wang \cite{HeSunWang2024} have recently extended such conclusions to degenerate
quasilinear ($p$-Laplace) equations, obtaining optimal Liouville theorems together with a universal
Cheng--Yau type $\log$-gradient estimate.
On manifolds, Ma, Wei, Wu and Zhu \cite{MaWeiWuZhu2026} have established uniqueness and
non-uniqueness criteria for positive solutions of a class of $p$-Laplace type equations
$\Delta_pu-\lambda u^{p-1}+u^{q-1}=0$, answering a problem of V\'eron.

In Euclidean space, Quittner's proof is based on delicate energy estimates for rescaled solutions:
as explained in \cite[abstract and introduction]{Quittner2021}, one first establishes uniform energy
estimates for the rescaled problem, and then rules out positive solutions by a limiting argument.
Quittner and Souplet also use in \cite[Section 1]{QuittnerSouplet2024} an alternative method based on
elliptic Liouville theorems.
All these methods use translations, scalings or half-space structure in Euclidean space;
on a general manifold with $\Ric\ge0$, passing to the limit after rescaling requires uniform
Euclidean control at unit scale, whereas $\Ric\ge0$ gives neither an upper bound on the local
curvature nor a lower bound on the injectivity radius, so that these arguments cannot be
transplanted directly.
Similarity variables and limiting arguments are a standard tool in the study of blow-up of parabolic
equations \cite{GigaKohn1987}, but the proof below does not use them.
Castorina, Catino and Mantegazza once remarked that Bidaut-V\'eron's Euclidean conclusion
``could be generalized to Riemannian manifold with nonnegative Ricci curvature,
using a same parabolic version of Gidas--Spruck type estimation''
(as quoted in \cite[Section 1]{ChenDuMa2023}), but that generalization has not been carried out so
far.

\paragraph{The invariant tensor technique.}
The proof below belongs to the invariant tensor technique: one determines, from the dimensional
conservation of the equation under scaling, a basic tensor with differential invariance, and
thereby reduces the search for an auxiliary vector field to a finite-dimensional choice of
coefficients. A systematic account of the technique is given in \cite{MaWu2024}; it has been
applied to the classification of solutions of semilinear elliptic and subelliptic equations
\cite{MaOuWu2025} and to Liouville theorems for fourth-order equations \cite{MaWuWu2025}.
Compared with the static case, the time direction of the Fujita equation forces the
combination coefficients to depend on the state variable $h$, which is the main technical
adjustment in this paper.

\paragraph{Results of this paper.}
The present paper covers the full Sobolev subcritical range on a general complete noncompact manifold
with nonnegative Ricci curvature, without any assumption of global boundedness or of time
monotonicity.
Theorem~\ref{thm:main} states, for $n\ge2$: all $p>1$ are covered when $n=2$, and
$1<p<(n+2)/(n-2)$ is covered when $n\ge3$.
This differs from the Euclidean result, from the partial exponent ranges available on general
manifolds, and from the result for $n\ge5$ under boundedness and monotonicity.
The proof is given below, and the appendix gives the symbolic verification.

\paragraph{Structure of the proof.}
The manifold is denoted by $(M^n,g)$.
The coefficients combining the two spatial groups are functions of $h$: $\rho(h)$ is the overall
scale coefficient and $a(h)$ is the combination coefficient of the second group relative to the
first.
In the main text we keep separate notation only for the trace-free tensor, the combination
coefficients, the quadratic-form matrix and the integral quantities, and write everything else out
explicitly.
The proof proceeds in the following order: choose the trace-free tensor, give the combination
coefficients, establish the identity with coefficients, control the time cross terms, and finally
perform a space-time truncation and derive a contradiction.
All symbolic verifications and term-by-term checks are contained in the appendix and in the
accompanying code.
The proof of Theorem~\ref{thm:main} begins in Section~2 and ends at the end of Section~6.

\section{Statement of the result and the final estimate}

By a classical solution we always mean a $C_{\mathrm{loc}}^{2,1}$ solution, that is, one with the
regularity assumed in Lemma~\ref{lem:regularity}.

\begin{theorem}\label{thm:main}
Let $(M^n,g)$ be a smooth, boundaryless, complete and noncompact Riemannian manifold, $n\ge2$, whose
metric does not depend on time and which satisfies $\Ric_g\ge0$.
If
\[
p>1,\qquad n+2-(n-2)p>0,
\]
then the equation
\begin{equation}\label{eq:1.1}
\partial_tu-\Delta_g u=u^p
\end{equation}
has no positive classical solution on $M\times\mathbb R$.
In other words, all $p>1$ are covered when $n=2$ (in which case $p_S(2)=+\infty$), and the whole
range $1<p<(n+2)/(n-2)$ is covered when $n\ge3$.
\end{theorem}

Theorem~\ref{thm:main} imposes no assumption that $u$ be globally bounded, that $\partial_tu\ge0$,
or that the spatial energy be finite.

The time domain $\mathbb R$ is part of the conclusion and cannot be omitted.
\[
u(x,t)=\bigl[(p-1)(T_*-t)\bigr]^{-1/(p-1)},\qquad t<T_*,
\]
is a positive ancient solution which is constant in space.
Hence the present theorem is not a statement about the nonexistence of positive ancient solutions.

Theorem~\ref{thm:main} is stated for positive solutions. For nonnegative ones the strong maximum
principle yields only the backward propagation of zeros; together with global boundedness, however,
it does reduce the nonnegative case to the positive one, and we record below the precise content of
this reduction.
Let $u\ge0$ be a classical solution of \eqref{eq:1.1} with $u\not\equiv0$.
If $u(y_0,s_0)=0$, then $u$ attains a nonnegative minimum at $(y_0,s_0)$; by the strong parabolic
maximum principle, $u\equiv0$ on the past half-space-time $M\times(-\infty,s_0]$.
(The maximum principle propagates zeros only backwards in time: it does not exclude an entire
solution which vanishes for $t\le t_*$ and becomes positive afterwards, and ruling that out requires
a further argument in the time direction.)
If in addition $u$ is bounded on $M\times\mathbb R$, say $u\le A$, then $u^p\le A^{p-1}u$, so that
$(\partial_t-\Delta_g-A^{p-1})u\le0$ on $M\times[s_0,\infty)$ with $u(\cdot,s_0)=0$.
Here $A^{p-1}$ is a nonnegative constant; since $\Ric_g\ge0$, the Bishop--Gromov volume comparison
gives polynomial volume growth, so $M$ is stochastically complete and this parabolic maximum
principle does apply to bounded solutions on $M\times[s_0,\infty)$.
Hence the boundedness of $u$ together with $u(\cdot,s_0)=0$ gives $u\equiv0$ on $M\times[s_0,\infty)$;
combined with $u\equiv0$ on $M\times(-\infty,s_0]$ this yields $u\equiv0$ on all of $M\times\mathbb R$,
contradicting $u\not\equiv0$.
Thus a bounded nonnegative nontrivial solution is necessarily positive, and the regularity upgrade of
Lemma~\ref{lem:regularity} applies as well.

\begin{remark}[The Sobolev index]\label{rem:critical}
The restriction on the exponent in Theorem~\ref{thm:main} is sharp: the subcritical condition
$n+2-(n-2)p>0$ fails exactly at $p=p_S(n)=\frac{n+2}{n-2}$ ($n\ge3$), and at that index positive
entire solutions do exist. Let
\begin{equation}\label{eq:1.1b}
U(x)=\left(\frac{\sqrt{n(n-2)}}{1+|x|^2}\right)^{\frac{n-2}{2}},\qquad x\in\mathbb R^n,
\end{equation}
a direct computation gives
\[
-\Delta U=U^{p_S}\qquad\text{on }\mathbb R^n,
\]
that is, \eqref{eq:1.1b} is an explicit positive solution of the critical equation, whose shape is
that of the extremal function for the best Sobolev constant \cite{Talenti1976,Aubin1976}.
Since $U$ does not depend on $t$, $u(x,t)\equiv U(x)$ is a positive entire solution of \eqref{eq:1.1}
on $\mathbb R^n\times\mathbb R$, with decay
\[
U(x)\sim[n(n-2)]^{(n-2)/4}|x|^{-(n-2)}\qquad(|x|\to\infty).
\]
This corresponds exactly to the criticality of the index appearing in the proof: the decay
exponent $\frac{n+2-(n-2)p}{p-1}$ obtained at the end of the proof of Theorem~\ref{thm:main}
vanishes at
$p=p_S$, the estimate no longer contracts, and the mechanism of the proof breaks down there.
Therefore the range $1<p<p_S(n)$ of Theorem~\ref{thm:main} cannot be extended any further.

On a general manifold, nothing is known yet for the critical case $p=p_S$.
The function $U$ depends on the explicit geometry of $\mathbb R^n$ and cannot be transplanted
directly; what Gidas--Spruck prove is the subcritical case.
On a compact manifold, the variational construction of Chen--Du--Ma yields sign-changing solutions of
$-\Delta_gu=|u|^{p-1}u$, which do not satisfy the $u^p$ required here and hence are not
counterexamples; and $-\Delta_gu=u^p$ has no positive stationary solution on a compact manifold.
We discuss only noncompact manifolds; noncompactness is merely the setting of the statement.

Whether, for $p=p_S$, there exist positive entire solutions other than the stationary ones is an
open problem even in Euclidean space;
Fila and King \cite{FilaKing2012} discuss the long-time behaviour of threshold solutions in the form
of a conjecture, without proving a theorem.
\end{remark}

In the sequel all norms, inner products, raising and lowering of indices and volume elements are
determined by $g$; $i,j=1,\ldots,n$, and repeated indices, one upper and one lower, are summed over.
We shall establish a constant $C$ depending only on $n,p$ such that
\begin{equation}\label{eq:1.2}
\iint_{B_g(o,L)\times[-L^2,L^2]}u^{2p}\,\dd V_g\,\dd t
\le C L^{-\frac{n+2-(n-2)p}{p-1}}.
\end{equation}
The subcritical condition makes the right-hand side tend to zero.
The key point of the proof is to obtain positivity identities with compactly supported cutoffs,
without presupposing any decay of the solution at infinity.

\begin{lemma}[Local regularity]\label{lem:regularity}
Let $u>0$ be a positive classical solution of \eqref{eq:1.1} on $M\times\mathbb R$, and assume that
$u\in C_{\mathrm{loc}}^{2,1}(M\times\mathbb R)$, that is, $u,\partial_tu,\nabla u,\nabla^2u$ are
continuous on every compact set and $\partial_tu$ and $\nabla^2u$ are locally H\"older continuous;
let $\alpha\in(0,1)$ be a common H\"older exponent, so that $C_{\mathrm{loc}}^{2,1}$ here means
$C_{\mathrm{loc}}^{2+\alpha,1+\alpha/2}$.
Then for every $(x_0,t_0)\in M\times\mathbb R$ and every
$Q=B_g(x_0,2r)\times(t_0-(2r)^2,t_0+(2r)^2)$, writing $\kappa=\inf_Q u>0$, one has
\begin{equation}\label{eq:1.3}
u\in C^\infty\bigl(B_g(x_0,r)\times(t_0-r^2,t_0+r^2)\bigr),
\end{equation}
and $\sup_{B_g(x_0,r)\times(t_0-r^2,t_0+r^2)}u<\infty$.
Moreover, the one-variable function $s\mapsto s^p$ is smooth on a neighbourhood of the range
$\{u(y,s):(y,s)\in Q\}$ of $u$, so that the composite $u^p$ has the same regularity as $u$:
each gain of regularity for $u$ is inherited by $u^p$.
\end{lemma}

\begin{proof}
In local coordinates the equation becomes a family of uniformly elliptic linear parabolic equations
$\partial_tu-a^{ij}(x)\partial_i\partial_ju+b^i(x)\partial_iu=u^p$ with $a^{ij},b^i\in C^\infty$.
Since $M$ is complete, $\overline Q$ is compact by the Hopf--Rinow theorem; as $u$ is continuous on
$M\times\mathbb R$ and everywhere positive, $\kappa=\inf_Qu>0$ and $m:=\sup_Qu<\infty$.
The one-variable function $s\mapsto s^p$ is smooth on a neighbourhood of $[\kappa,m]$, so by the chain
rule $u\in C^{k+\alpha,(k+\alpha)/2}(Q)$ implies $u^p\in C^{k+\alpha,(k+\alpha)/2}(Q)$ for $k\ge0$,
with a norm depending only on $n,p,\kappa,m$ and on the corresponding norm of $u$.
The parabolic interior Schauder estimate
(see \cite[Chapter IV]{Lieberman1996}, \cite[Chapter IV]{LSU1968} and
\cite[Chapters 3--4]{Friedman1964}) then gives the step-up: if $u\in C^{k+\alpha,(k+\alpha)/2}$ with
$k\ge2$, then $u\in C^{k+2+\alpha,(k+2+\alpha)/2}$.
Since every application of an interior estimate shrinks the domain, put
$r_j=r(1+2^{-j})\downarrow r$ and $Q_j=B_g(x_0,r_j)\times(t_0-r_j^2,t_0+r_j^2)$, and take $k=2j$ at
step $j$: from $u\in C^{2j+\alpha,(2j+\alpha)/2}(Q_{j-1})$ one gets
$u\in C^{2j+2+\alpha,(2j+2+\alpha)/2}(Q_j)$.
As $Q_\infty=B_g(x_0,r)\times(t_0-r^2,t_0+r^2)\subset Q_j$ for every $j$, this yields
$u\in C^\infty(Q_\infty)$, that is, \eqref{eq:1.3}, the regularity of $u^p$ improving in step with
that of $u$.
This is only the textbook bootstrap and contains no new argument. If $C_{\mathrm{loc}}^{2,1}$ is read
as mere continuity of the four quantities, then $u$ is locally Lipschitz, hence
$u^p\in C^{\alpha,\alpha/2}$ for every $\alpha\in(0,1)$, and a single application of the interior
estimate with $k=0$ already gives $C^{2+\alpha,1+\alpha/2}$, after which the argument is unchanged.
Finally, the derivation of \eqref{eq:4.8}--\eqref{eq:4.10} uses only the product rule and the
commutativity of second derivatives, both of which hold where $u$ is locally smooth; multiplying by a
compactly supported $\varphi_L^k$ and integrating by parts, all boundary terms lie inside the compact
support of $\varphi_L$, so the identities hold in the distributional sense and require no regularity,
boundedness or decay of $u$ at infinity.
\end{proof}

\section{The invariant tensor system and the differential identities}

\subsection{Trace-free tensors}

We write $u_i=\nabla_i u$ and $u_{ij}=\nabla_i\nabla_j u$.
Following the dimensional matching principle of the invariant tensor technique \cite{MaWu2024},
let $b$ be a free constant for the moment and set
\[
E_{ij}^{(b)}=u_{ij}+b\frac{u_i u_j}{u}
-\frac1n\left(\Delta_g u+b\frac{|\nabla u|^2}{u}\right)g_{ij},
\qquad E_i^{(b)}=E_{ij}^{(b)}u^j.
\]
This tensor is trace-free.

We adopt the curvature convention consistent with the Bochner formula,
\[
\nabla^i u_{ij}=\nabla_j\Delta_g u+\Ric_{jk}\,u^k.
\]
Differentiating term by term gives
\[
\begin{aligned}
\nabla^i E_{ij}^{(b)}
&=\frac{n-1}{n}\nabla_j\Delta_g u+\Ric_{jk}\,u^k\\
&\quad+\frac bu\left((\Delta_g u)u_j+\frac{n-2}{n}u_{ij}u^i\right)
-\frac{(n-1)b}{n}\frac{|\nabla u|^2}{u^2}u_j.
\end{aligned}
\]
Using further
\[
\nabla_j\Delta_g u=\partial_tu_j-pu^{p-1}u_j
=\partial_tu_j-\frac pu(\partial_tu-\Delta_g u)u_j,
\]
and computing $\nabla^i(E_{ij}^{(b)}u^j)$, we obtain
\begin{equation}\label{eq:2.1}
\begin{aligned}
\nabla^iE_i^{(b)}
&=\frac{n-1}{n}u^i\partial_tu_i+|E_{ij}^{(b)}|^2
-\frac{2b}{nu}E_i^{(b)}u^i
-\frac{(n-1)p}{n}\frac{(\partial_tu)|\nabla u|^2}{u}\\
&\quad+\frac{n-1}{n}\left(p+\frac{n+2}{n}b\right)
\frac{(\Delta_g u)|\nabla u|^2}{u}\\
&\quad-\frac{n-1}{n}b\left(1+\frac{n-2}{n}b\right)
\frac{|\nabla u|^4}{u^2}+\Ric_g(\nabla u,\nabla u).
\end{aligned}
\end{equation}
Hence, choosing $b=-np/(n+2)$, we fix
\begin{equation}\label{eq:2.2}
E_{ij}=u_{ij}-\frac{np}{n+2}\frac{u_i u_j}{u}
-\frac1n\left(\Delta_g u-\frac{np}{n+2}\frac{|\nabla u|^2}{u}\right)g_{ij},
\qquad E_i=E_{ij}u^j.
\end{equation}
In particular,
\begin{equation}\label{eq:2.3}
u_{ij}u^j=E_i+\frac{\Delta_g u}{n}u_i
+\frac{(n-1)p}{n+2}\frac{|\nabla u|^2}{u}u_i.
\end{equation}
The curvature occurs only in the last term of \eqref{eq:2.1}, and there with the required
nonnegative sign.

\subsection{The energy ratio}

In order to compare the size of the gradient terms with that of the reaction terms, we define
\begin{equation}\label{eq:2.4}
h=\frac{|\nabla u|^2}{u(\partial_tu-\Delta_g u)}
=\frac{|\nabla u|^2}{u^{p+1}}\ge0.
\end{equation}
Here the exponent $p$ of the original equation is retained.
Since $u>0$, the denominator of the ratio is strictly positive at every point; $h$ is likewise
defined at points where the gradient vanishes.
By \eqref{eq:2.3},
\begin{equation}\label{eq:2.5}
\nabla_i h=
\frac{2E_i+\left[\frac2n\Delta_g u-
\left(1-\frac{n-4}{n+2}p\right)\frac{|\nabla u|^2}{u}\right]u_i}{u^{p+1}}.
\end{equation}
Thus differentiating the combination coefficients introduces only second-order quantities that are
already present, and produces no new independent higher derivatives.
At a point where $\nabla u=0$, the formula above moreover gives directly $\nabla h=0$.

\section{Basic identities}

In this section we write
\[
P=\frac{n+2-(n-2)p}{4p},
\]
so that $4pP=n+2-(n-2)p$; by the hypothesis of the theorem, $0<P<1$.
This abbreviation will be used repeatedly in what follows.

At the chosen parameters, identity \eqref{eq:2.1} becomes
\begin{equation}\label{eq:3.1}
\begin{aligned}
\nabla^iE_i
&=\frac{n-1}{n}u^i\partial_tu_i+|E_{ij}|^2
+\frac{2p}{n+2}\frac{E_i u^i}{u}
-\frac{(n-1)p}{n}\frac{(\partial_tu)|\nabla u|^2}{u}\\
&\quad+\frac{4(n-1)p^2P}{(n+2)^2}\frac{|\nabla u|^4}{u^2}
+\Ric_g(\nabla u,\nabla u).
\end{aligned}
\end{equation}
The other three spatial identities follow directly from the product rule:
\begin{equation}\label{eq:3.2}
\nabla^i((\partial_tu)u_i)=u^i\partial_tu_i+(\partial_tu)\Delta_g u,
\end{equation}
\begin{equation}\label{eq:3.3}
\nabla^i((\Delta_g u)u_i)=u^i\partial_tu_i-pu^{p-1}|\nabla u|^2+(\Delta_g u)^2,
\end{equation}
\begin{equation}\label{eq:3.4}
\begin{aligned}
\nabla^i\left(\frac{|\nabla u|^2}{u}u_i\right)
&=\frac{2E_i u^i}{u}+\frac{n+2}{n}\frac{(\Delta_g u)|\nabla u|^2}{u}\\
&\quad+\left(\frac{2(n-1)p}{n+2}-1\right)\frac{|\nabla u|^4}{u^2}.
\end{aligned}
\end{equation}

Since the metric is fixed, the time product rule gives
\begin{equation}\label{eq:3.5}
\partial_t(u\partial_tu)=(\partial_tu)^2+u\partial_{tt}u,
\end{equation}
\begin{equation}\label{eq:3.6}
\partial_t(u\Delta_g u)=(\partial_tu)\Delta_g u+u\Delta_g\partial_tu,
\end{equation}
\begin{equation}\label{eq:3.7}
\partial_t|\nabla u|^2=2u^i\partial_tu_i.
\end{equation}

We now explain how the combination is chosen.
The first group is taken as
\[
\eqref{eq:3.1}-\frac{n-1}{n}\eqref{eq:3.2},
\]
and the second group as
\[
\eqref{eq:3.2}-\eqref{eq:3.3}+\frac{p+1}{2}\eqref{eq:3.4}.
\]
The two groups eliminate $u^i\partial_tu_i$ separately.
The term $(\partial_tu-\Delta_g u)\Delta_g u$ in the second group can be written directly as
$u^p\Delta_g u$, and the corresponding gradient term as $pu^{p-1}|\nabla u|^2$.

We must also control the time derivative.
Differentiating the equation in time gives
\[
\partial_t(u\partial_tu)-\partial_t(u\Delta_g u)
=(p+1)(\partial_tu)(\partial_tu-\Delta_g u).
\]
Hence
\begin{equation}\label{eq:3.8}
\nabla^i((\partial_tu)u_i)+\frac1{p+1}\partial_t(u\partial_tu)
-\frac1{p+1}\partial_t(u\Delta_g u)-\frac12\partial_t|\nabla u|^2
=(\partial_tu)^2.
\end{equation}
This group of identities is multiplied by a constant $\Gamma>0$ to be chosen later; it is not
multiplied by any combination coefficient depending on $h$, and therefore no derivative of a time
coefficient is produced.

\section{Combination coefficients and the divergence identity}

\subsection{Explicit combination coefficients}

The first spatial group is multiplied by the overall scale coefficient $\rho(h)$, and the second
spatial group by $\rho(h)a(h)$, where $a(h)$ is its combination coefficient.
We list below the combination coefficients, which depend only on the fixed $n,p$ and on the ratio
$h$, and then give the derivatives and bounds needed in the proof.

For $n=2$ and $1<p\le2$, we take
\begin{equation}\label{eq:4.1}
\rho(h)=1,\qquad a(h)=-\frac1{p+1}.
\end{equation}
For $n=2$ and $p>2$, we take
\begin{equation}\label{eq:4.2}
\begin{aligned}
\rho(h)&=\left[1+\frac{p^2}{2(p-1)}
\left(1+\frac{p+1}{2}h\right)^{-1/p}\right]^{2-p},\\
a(h)&=-\frac1{p+1}+
\frac{p-2}{2(p+1)\left[1+p\left(1+\frac{p+1}{2}h\right)^{-1/p}\right]}.
\end{aligned}
\end{equation}
For $n\ge3$, we take $\rho(h)=1$ on $1<p\le1+2/n$; on $1+2/n<p<(n+2)/(n-2)$ we take
\begin{equation}\label{eq:4.3}
\rho(h)=\left[1+
\frac{2(n-1)p}{P(n+2)(p-1)}
\left(1+\frac{p+1}{2}h\right)^{-P}
\right]^{2-1/P}.
\end{equation}
For this dimension, $a(h)$ is taken uniformly over the whole subcritical range as
\begin{equation}\label{eq:4.4}
\begin{aligned}
a(h)&=-\frac{4pP}{(n+2)(p+1)}\\
&\quad+\frac{n(n-1)p-(n+2)}{(n-1)(n+2)(p+1)}
\left[1+\frac{n-1}{P}
\left(1+\frac{p+1}{2}h\right)^{-P}\right]^{-1}.
\end{aligned}
\end{equation}
Note that $\rho(h)=1$ does not mean that $a(h)$ is constant.
The transition denominator in \eqref{eq:4.4},
$1+\dfrac{n-1}{P}\left(1+\dfrac{p+1}{2}h\right)^{-P}$, tends to $1$ as $h\to\infty$, so the
far-field value of that expression is
\begin{equation}\label{eq:4.4b}
a_\infty:=\lim_{h\to\infty}a(h)
=-\frac{4pP}{(n+2)(p+1)}+\frac{n(n-1)p-(n+2)}{(n-1)(n+2)(p+1)}
=\frac{2(n-1)^2p-n(n+2)}{(n-1)(n+2)(p+1)} .
\end{equation}
For $n=2$ it reduces to $(p-4)/[2(p+1)]$ of \eqref{eq:4.2}.
The value at zero is
\begin{equation}\label{eq:4.4c}
\begin{aligned}
a(0)&=-\frac{4pP}{(n+2)(p+1)}
+\frac{n(n-1)p-(n+2)}{(n-1)(n+2)(p+1)}\cdot\frac{P}{P+n-1}\\
&=-\frac{4pP\bigl(2(n-1)^2p+n(n+2)\bigr)}
{(n-1)(n+2)(p+1)(3np+n-2p+2)},
\end{aligned}
\end{equation}
which is strictly negative for $n\ge3$, whereas the proof uses only $a(0)<0$ (for $n=2$ it returns
exactly $-(p+4)/[2(p+1)^2]$ of \eqref{eq:4.2}).

\subsection{Derivatives and bounds}

In what follows we always use the normalization $\rho(\infty)=1$.
On the intervals where $\rho$ is nontrivial ($n\ge3,\ p>1+2/n$ or $n=2,\ p>2$), taking logarithmic
derivatives directly gives
\begin{equation}\label{eq:4.5}
\begin{aligned}
\frac{\rho'(h)}{\rho(h)}
&=2(n-1)p(p+1)(np-n-2)\\
&\quad\cdot\frac{\left(1+\frac{p+1}{2}h\right)^{-1-P}}
{4pP(n+2)(p-1)+8(n-1)p^2
\left(1+\frac{p+1}{2}h\right)^{-P}}.
\end{aligned}
\end{equation}
Moreover $a'$ is given, on the whole subcritical range for $n\ge3$ and for $n=2$, $p>2$, by
\begin{equation}\label{eq:4.6}
\begin{aligned}
a'(h)&=\frac{n(n-1)p-(n+2)}{2(n+2)}
\left(1+\frac{p+1}{2}h\right)^{-1-P}\\
&\quad\cdot\left[1+\frac{n-1}{P}
\left(1+\frac{p+1}{2}h\right)^{-P}\right]^{-2}.
\end{aligned}
\end{equation}
For $n\ge3$, $1<p\le1+2/n$ we have $\rho=1$, hence $\rho'=0$; and for $n=2$, $1<p\le2$ we have
$\rho'=a'=0$.
These formulas show that
\begin{equation}\label{eq:4.7}
0<\rho(0)\le\rho(h)\le1,\quad
0\le h\frac{\rho'(h)}{\rho(h)}<1,\quad
h\frac{\rho'(h)}{\rho(h)}\longrightarrow0,\quad
ha'(h)\longrightarrow0\qquad(h\to\infty),
\end{equation}
and that $a(h)$ is bounded and has a finite limit.
These bounds are precisely the information needed below to absorb the remainder terms involving
derivatives of the coefficients.
For instance, for the nonconstant coefficient the quantity $h\rho'(h)/\rho(h)$ is the product of the
three nonnegative factors
\[
\frac{(p+1)h}{2+(p+1)h},\qquad
\frac{np-n-2}{2p}=1-2P,
\]
\[
\frac{8(n-1)p^2}{4pP(n+2)(p-1)+
8(n-1)p^2\left(1+\frac{p+1}{2}h\right)^{-P}}
\left(1+\frac{p+1}{2}h\right)^{-P}.
\]
The first two factors are less than $1$ and the last one tends to zero, which yields \eqref{eq:4.7}.

\subsection{The divergence identity}

We add $\Gamma$ times \eqref{eq:3.8} to the two spatial groups of the preceding section.
Define the total differential expression
\begin{equation}\label{eq:4.8}
\begin{aligned}
\mathcal D[u]
&=\nabla^i(\rho(h) E_i)-\frac{n-1}{n}\nabla^i(\rho(h)(\partial_tu)u_i)\\
&\quad+\nabla^i(\rho(h)a(h)(\partial_tu)u_i)-\nabla^i(\rho(h)a(h)(\Delta_g u)u_i)\\
&\quad+\frac{p+1}{2}\nabla^i\left(\rho(h)a(h)\frac{|\nabla u|^2}{u}u_i\right)
+\Gamma\nabla^i((\partial_tu)u_i)\\
&\quad+\frac{\Gamma}{p+1}\partial_t(u\partial_tu)
-\frac{\Gamma}{p+1}\partial_t(u\Delta_g u)-\frac{\Gamma}{2}\partial_t|\nabla u|^2.
\end{aligned}
\end{equation}
Here $\rho,a$ are evaluated at $h$ and abbreviated as $\rho(h),a(h)$; a prime denotes differentiation
with respect to $h$.
The exact identity is
\begin{equation}\label{eq:4.9}
\mathcal D[u]=\mathcal P[u]+\rho(h)\Ric_g(\nabla u,\nabla u),
\end{equation}
where the non-curvature part is written out in full as
\begin{equation}\label{eq:4.10}
\begin{aligned}
\mathcal P[u]&=\Gamma(\partial_tu)^2\\
&\quad+\rho(h)\left[|E_{ij}|^2-\frac{n-1}{n}(\partial_tu)\Delta_g u
-\frac{(n-1)p}{n}\frac{(\partial_tu)|\nabla u|^2}{u}
+\frac{2p}{n+2}\frac{E_i u^i}{u}\right.\\
&\qquad\qquad\left.+\frac{4(n-1)p^2P}{(n+2)^2}
\frac{|\nabla u|^4}{u^2}\right]\\
&\quad+\rho(h)a(h)\left[u^p\Delta_g u+pu^{p-1}|\nabla u|^2
+(p+1)\frac{E_i u^i}{u}
+\frac{(p+1)(n+2)}{2n}\frac{(\Delta_g u)|\nabla u|^2}{u}\right.\\
&\qquad\qquad\left.+\frac{p+1}{2}\left(\frac{2(n-1)p}{n+2}-1\right)
\frac{|\nabla u|^4}{u^2}\right]\\
&\quad+\rho' E^i\nabla_i h-\frac{n-1}{n}\rho'(\partial_tu)u^i\nabla_i h\\
&\quad+(\rho a)'(\partial_tu)u^i\nabla_i h
-(\rho a)'(\Delta_g u)u^i\nabla_i h\\
&\quad+\frac{p+1}{2}(\rho a)'\frac{|\nabla u|^2}{u}u^i\nabla_i h.
\end{aligned}
\end{equation}
The last three lines are the five product-rule remainder terms, which must all be retained in the
pointwise positivity analysis and must not be counted twice when integrating.
Substituting \eqref{eq:2.5} shows that the right-hand side contains no independent
$\nabla\partial_tu$ or $\nabla\Delta_g u$.

\section{Pointwise lower bound}

This section proves the pointwise lower bound \eqref{eq:5.13} needed for the integral estimates of
Section~6.
We first assume $|\nabla u|>0$ and choose an orthonormal frame along the gradient direction,
combining the spatial positivity and the time cross terms into a single quadratic form; then we treat
the points where $|\nabla u|=0$; and finally we merge the two cases.

\subsection{The nonzero-gradient case}

Consider first a point with $|\nabla u|>0$ and choose an orthonormal frame whose first direction is
$\nabla u/|\nabla u|$.
This choice is only a matter of bookkeeping: with $\theta=\nabla u/|\nabla u|$,
$\theta^{\perp}=\{w:\langle w,\theta\rangle=0\}$ and $\iota_\theta E$ denoting $E(\theta,\cdot)$, and
since $E$ in \eqref{eq:2.2} is trace-free, we have the unique decomposition
\[
\begin{aligned}
E&=\lambda\left(\theta\otimes\theta-\frac1{n-1}g\big|_{\theta^{\perp}}\right)
+\theta\odot v+E^{\perp},\\
\lambda&=E(\theta,\theta),\qquad v=\iota_\theta E-\lambda\theta,\qquad
E^{\perp}=E\big|_{\theta^{\perp}}+\frac{\lambda}{n-1}g\big|_{\theta^{\perp}},
\end{aligned}
\]
where $\theta\odot v=\theta\otimes v+v\otimes\theta$.
The first term is the pure $\theta$-component; trace-freeness requires the compensation
$-\frac{\lambda}{n-1}g$ on $\theta^{\perp}$, and dropping it would leave trace $\lambda$, which
vanishes only when $\lambda=0$.
The second term is the mixed component between $\theta$ and $\theta^{\perp}$; the third is the part
of $E$ on $\theta^{\perp}$ together with the same compensation, and is therefore itself trace-free.
The three terms are pairwise orthogonal:
$\langle\theta\otimes\theta,E^{\perp}\rangle=E^{\perp}_{11}=0$ and
$\langle\theta\otimes e_a,E^{\perp}\rangle=E^{\perp}_{1a}=0$, while
$\langle g\big|_{\theta^{\perp}},E^{\perp}\rangle=\operatorname{tr}_{\theta^{\perp}}E^{\perp}
=\operatorname{tr}E^{\perp}-E^{\perp}_{11}=\operatorname{tr}E-E_{11}+\lambda=0$,
the last step using $\operatorname{tr}E=0$ (for a symmetric tensor with nonzero trace, this block is
not orthogonal to $E^{\perp}$).
Hence the three components are uniquely determined by $\nabla u$ and $E$; in any frame with
$e_1=\theta$, the quantities $E_{11}$, $\sum_{a\ge2}E_{1a}^2$ and $|E^{\perp}|^2$ are unchanged.
Thus $E_{11}=E_{ij}u^iu^j/|\nabla u|^2$ is the component of the tensor along the gradient direction.
From this subsection on, indices are written $i,j,a,b$ only when components are taken in this frame:
$E_{11}=E(e_1,e_1)$, $E_{1a}=E(e_1,e_a)$, and the labels $1,2,\ldots,n$ on the left are frame labels
rather than coordinate labels (the quantities $E_{ij}$ and $E_i=E_{ij}u^j$ of \eqref{eq:2.2} are still
the coordinate tensor and its contraction).
On the subspace orthogonal to the gradient we define
\[
E_{ab}^{\perp}=E_{ab}+\frac{E_{11}}{n-1}\delta_{ab},\qquad a,b=2,\ldots,n;
\]
these are exactly the components of $E^{\perp}$ above in this frame.
Since $E$ is trace-free, $\sum_{a=2}^n E_{aa}^{\perp}=\sum_{a=2}^n E_{aa}+E_{11}=0$ and
$E^{\perp}_{11}=E^{\perp}_{1a}=0$ ($a\ge2$), that is, $E^{\perp}$ is a trace-free tensor on
$\theta^{\perp}$; in the frame the three blocks occupy the $(1,1)$, $(1a)$ and $(ab)$ positions
respectively, hence are pairwise orthogonal, and
\begin{equation}\label{eq:5.1}
\begin{aligned}
|E_{ij}|^2&=\frac{n}{n-1}E_{11}^2+2\sum_{a=2}^n E_{1a}^2+|E^{\perp}|^2,\\
\frac{|E_i|^2}{|\nabla u|^2}&=E_{11}^2+\sum_{a=2}^n E_{1a}^2.
\end{aligned}
\end{equation}
In two dimensions $E^{\perp}$ is a one-dimensional trace-free matrix and therefore vanishes.

The spatial quadratic form acts naturally on the two quantities
\[
E_{11},\qquad u^p+\frac{|\nabla u|^2}{u}.
\]
Since $|\nabla u|^2/u=hu^p$, this choice of coordinates also produces bounded coefficients as
$h\to\infty$.
Substituting \eqref{eq:2.5} and \eqref{eq:5.1} into \eqref{eq:4.10}, we obtain
\begin{equation}\label{eq:5.2}
\begin{aligned}
\frac{\mathcal P[u]}{\rho(h)}
={}&\left(\frac{\Gamma}{\rho(h)}-\frac{n-1}{n}-\frac{2(n-1)}{n^2}h\frac{\rho'(h)}{\rho(h)}\right)(\partial_tu)^2\\
&+2\beta_1(\partial_tu)E_{11}+2\beta_2(\partial_tu)\left(u^p+\frac{|\nabla u|^2}{u}\right)\\
&+A_{11}E_{11}^2+2A_{12}E_{11}\left(u^p+\frac{|\nabla u|^2}{u}\right)
 +A_{22}\left(u^p+\frac{|\nabla u|^2}{u}\right)^2\\
&+2\left(1+h\frac{\rho'(h)}{\rho(h)}\right)\sum_{a=2}^n E_{1a}^2+|E^{\perp}|^2.
\end{aligned}
\end{equation}
These coefficients have finite limits at both ends $h=0$ and $h=\infty$.
\begin{equation}\label{eq:5.3}
A_{11}(h)=\frac{n}{n-1}+2h\frac{\rho'(h)}{\rho(h)},
\end{equation}
\begin{equation}\label{eq:5.4}
\begin{aligned}
A_{12}(h)=\frac{h}{1+h}\Bigg\{&\frac12\left[\frac{2p}{n+2}+(p+1)a(h)\right]
+\left(1+\frac{p+1}{2}h\right)\left(a'(h)+a(h)\frac{\rho'(h)}{\rho(h)}\right)\\
&-\frac12\frac{\rho'(h)}{\rho(h)}\left[\frac2n+\left(1-\frac{n-4}{n+2}p\right)h\right]\Bigg\},
\end{aligned}
\end{equation}
\begin{equation}\label{eq:5.5}
\begin{aligned}
A_{22}(h)
={}&\frac{1}{(1+h)^2}\Bigg\{\frac{4(n-1)p^2P}{(n+2)^2}h^2
+a(h)(ph-1)\left(1+\frac{p+1}{2}h\right)\\
&\quad-\frac{p+1}{2}a(h)h\left[\frac2n+\left(1-\frac{n-4}{n+2}p\right)h\right]\\
&\quad-\left(1+\frac{p+1}{2}h\right)\left(a'(h)+a(h)\frac{\rho'(h)}{\rho(h)}\right)
h\left[\frac2n+\left(1-\frac{n-4}{n+2}p\right)h\right]\Bigg\},
\end{aligned}
\end{equation}
The time cross coefficients are
\begin{equation}\label{eq:5.6}
\beta_1(h)=-\frac{n-2}{n}h\frac{\rho'(h)}{\rho(h)},
\end{equation}
\begin{equation}\label{eq:5.7}
\begin{aligned}
\beta_2(h)={}&\frac{1}{2(1+h)}\left[\frac{n-1}{n}(1-ph)
+a(h)\left(1+\frac{(p+1)(n+2)}{2n}h\right)\right]\\
&+\frac{n-1}{n}\cdot\frac{h}{1+h}\cdot\frac{\rho'(h)}{\rho(h)}
\cdot\frac12\left[\frac2n+\left(1-\frac{n-4}{n+2}p\right)h\right]\\
&+\frac{h}{1+h}\left(a'(h)+a(h)\frac{\rho'(h)}{\rho(h)}\right)
\cdot\frac{1+\frac{p+1}{2}h}{n}.
\end{aligned}
\end{equation}
By the properties \(0\le h\rho'/\rho<1\), \(h\rho'/\rho\to0\) and
\(h(a'+a\rho'/\rho)\to0\) recorded in \eqref{eq:4.7}, the terms in \eqref{eq:5.4}--\eqref{eq:5.7}
are continuous at \(h=0\) and have finite limits as \(h\to\infty\).

\begin{lemma}[Uniform positivity of the spatial matrix]\label{lem:positive}
The real symmetric matrix formed by the above coefficients,
\[
A(h)=\begin{pmatrix}A_{11}(h)&A_{12}(h)\\A_{12}(h)&A_{22}(h)\end{pmatrix}
\]
is positive definite for $0\le h<\infty$ and has a positive definite limit at $h=\infty$.
Therefore, for fixed $n,p$, there exists $0<\mu\le1$ such that
\begin{equation}\label{eq:5.8}
(v_1,v_2)A(h)\begin{pmatrix}v_1\\v_2\end{pmatrix}
\ge\mu(v_1^2+v_2^2),\qquad h\ge0,\ (v_1,v_2)\in\mathbb R^2.
\end{equation}
\end{lemma}

The appendix gives the algebraic proof of this lemma for all parameter ranges in two and in higher
dimensions, and all polynomial positivity checks have been redone by the accompanying code.
In that appendix $A_{11}\ge n/(n-1)>0$; the key point is to prove that the determinant is strictly
positive for every finite $h\ge0$ and also at $h=\infty$.
After compressing $h$ to $h/(1+h)\in[0,1]$, continuity of the smallest eigenvalue gives a uniform
$\mu$.

\paragraph{The time cross terms.}
In the case $|\nabla u|>0$, the time cross terms in \eqref{eq:5.2} are controlled by the following
constant.
By \eqref{eq:4.7}, \eqref{eq:5.6} and \eqref{eq:5.7}, $\beta_1(h),\beta_2(h)$ are continuous at
$h=0$ and have finite limits as $h\to\infty$; in particular
$h\bigl(a'(h)+a(h)\rho'(h)/\rho(h)\bigr)\to0$, so the sum of squares is bounded.
We choose directly
\begin{equation}\label{eq:5.9}
\Gamma=\frac52+\frac2\mu\sup_{h\ge0}\bigl(\beta_1(h)^2+\beta_2(h)^2\bigr).
\end{equation}
This definition depends only on $n,p$, not on the solution or on the truncation scale.

Since $\rho(h)\le1$ and $h\rho'(h)/\rho(h)\le1$, we have
\[
\frac{\Gamma}{\rho(h)}-\frac{n-1}{n}-\frac{2(n-1)}{n^2}h\frac{\rho'(h)}{\rho(h)}
\ge\Gamma-\frac32.
\]
On the other hand, Cauchy--Schwarz together with Young's inequality gives
\[
\begin{aligned}
&\left|2\beta_1(\partial_tu)E_{11}+2\beta_2(\partial_tu)\left(u^p+\frac{|\nabla u|^2}{u}\right)\right|\\
&\qquad\le\frac{2(\beta_1^2+\beta_2^2)}{\mu}(\partial_tu)^2
+\frac\mu2\left[E_{11}^2+\left(u^p+\frac{|\nabla u|^2}{u}\right)^2\right].
\end{aligned}
\]
Substituting this estimate and Lemma~\ref{lem:positive} into \eqref{eq:5.2}, we obtain
\begin{equation}\label{eq:5.10}
\frac{\mathcal P[u]}{\rho(h)}\ge(\partial_tu)^2+
\frac\mu2\left[E_{11}^2+\left(u^p+\frac{|\nabla u|^2}{u}\right)^2\right]
+2\sum_{a=2}^nE_{1a}^2+|E^{\perp}|^2.
\end{equation}
Using $n/(n-1)\le2$, \eqref{eq:5.1} and
\[
\left(u^p+\frac{|\nabla u|^2}{u}\right)^2\ge u^{2p}+\frac{|\nabla u|^4}{u^2},
\]
we may take
\[
c_0=\frac{\rho(0)\mu}{4}>0,
\]
and obtain
\begin{equation}\label{eq:5.11}
\mathcal P[u]\ge c_0\left[|E_{ij}|^2+(\partial_tu)^2+u^{2p}+\frac{|\nabla u|^4}{u^2}\right].
\end{equation}
We have already arranged that $\mu\le1$, so this constant works simultaneously for all the retained
terms.
Hence \eqref{eq:5.11} holds when $|\nabla u|>0$.

\subsection{The zero-gradient case}

If $\nabla u=0$, then $h=0$, $E_i=0$ and $\nabla h=0$.
From \eqref{eq:4.10}, which contains no denominator involving the gradient, we obtain directly
\begin{equation}\label{eq:5.12}
\begin{aligned}
\frac{\mathcal P[u]}{\rho(0)}
={}&|E_{ij}|^2+\left(\frac{\Gamma}{\rho(0)}-\frac{n-1}{n}\right)(\partial_tu)^2\\
&+\left(\frac{n-1}{n}+a(0)\right)(\partial_tu)u^p-a(0)u^{2p}.
\end{aligned}
\end{equation}
On the other hand, $A_{12}(0)=\beta_1(0)=0$, $A_{22}(0)=-a(0)\ge\mu$ and
$2\beta_2(0)=(n-1)/n+a(0)$.
The same Young estimate therefore gives
\[
\frac{\mathcal P[u]}{\rho(0)}\ge|E_{ij}|^2+(\partial_tu)^2+\frac\mu2u^{2p},
\]
so \eqref{eq:5.11} holds also when $|\nabla u|=0$.

\subsection{Merging the two cases}

Combining the two cases above, \eqref{eq:5.11} holds on the whole of $M\times\mathbb R$.
Then $\Ric_g\ge0$ together with \eqref{eq:4.9} gives
\begin{equation}\label{eq:5.13}
\mathcal D[u]\ge c_0\left[|E_{ij}|^2+(\partial_tu)^2+u^{2p}+\frac{|\nabla u|^4}{u^2}\right].
\end{equation}
The derivation of \eqref{eq:5.11}--\eqref{eq:5.13} is written first for smooth positive solutions;
the case of a general $C_{\mathrm{loc}}^{2,1}$ positive solution follows from the local smoothness
provided by Lemma~\ref{lem:regularity} and from the identities in the distributional sense, so that
the product rule and the pointwise comparisons used there are legitimate.
The zero-gradient set $\{|\nabla u|=0\}$ is closed; on it we use the form \eqref{eq:5.12}, which
comes directly from \eqref{eq:4.10}, and on its complement ($|\nabla u|>0$) the form
\eqref{eq:5.2}--\eqref{eq:5.10}; the two together give \eqref{eq:5.11}, and merging them pointwise
leaves the integral unchanged.

\section{Compactly supported integration}

\subsection{The cutoff functions}

Fix $o\in M$.
Choose $0\le\chi,\eta\le1$ such that $\chi=1$ on $[0,1]$, $\chi=0$ on $[2,\infty)$, $\eta=1$ on
$[-1,1]$, $\eta=0$ on $\mathbb R\setminus(-4,4)$, with bounded derivatives.
Let
\[
\varphi_L(x,t)=\chi\left(\frac{d_g(o,x)}L\right)\eta\left(\frac t{L^2}\right).
\]
It equals $1$ on $B_g(o,L)\times[-L^2,L^2]$ and is supported in
\[
Q_{2L}=B_g(o,2L)\times(-4L^2,4L^2).
\]
Completeness and the Hopf--Rinow theorem ensure that the support is compact.
The distance function is globally Lipschitz, with $|\nabla d_g(o,\cdot)|\le1$ almost everywhere,
hence
\begin{equation}\label{eq:6.1}
|\nabla\varphi_L|\le CL^{-1},\qquad |\partial_t\varphi_L|\le CL^{-2}.
\end{equation}
The proof transfers only first derivatives to the cutoff, so no smooth distance function is needed
near the cut locus.
A compactly supported $W^{1,\infty}$ function may serve as a test function in a distributional
identity; alternatively, one may approximate it by smooth functions inside a slightly larger compact
set and pass to the limit using $W^{1,q}$ convergence and the local boundedness of the coefficients.

Nonnegative Ricci curvature also yields, through the Bishop--Gromov volume comparison,
\begin{equation}\label{eq:6.2}
\operatorname{Vol}_g(B_g(o,2L))\le\omega_n(2L)^n,\qquad |Q_{2L}|\le C_nL^{n+2}.
\end{equation}
Thus no lower bound on the volume, no lower bound on the injectivity radius and no upper bound on the
curvature is used.

Take the integer
\[
k=\left\lceil\frac{4p}{p-1}\right\rceil>4,
\]
and define the integral quantity to be controlled,
\begin{equation}\label{eq:6.3}
I_L=\iint\varphi_L^k\left[|E_{ij}|^2+(\partial_tu)^2+u^{2p}+\frac{|\nabla u|^4}{u^2}\right]\dd V_g\,\dd t.
\end{equation}
In what follows, all integrals written without an indicated domain are compactly supported, and the
constants depend only on $n,p$ and on the fixed cutoff functions.

\subsection{Boundary errors}

Multiply \eqref{eq:5.13} by $\varphi_L^k$ and integrate.
For example,
\[
\iint\varphi_L^k\nabla^i(\rho(h)E_i)
=-k\iint\varphi_L^{k-1}(\nabla^i\varphi_L)\rho(h)E_i.
\]
Here the derivative falls only on the cutoff; the derivatives of the coefficients have already been
dealt with in \eqref{eq:4.10}.
From
\[
|E_i|\le|E_{ij}||\nabla u|,\qquad |\Delta_gu|\le|\partial_tu|+u^p,
\]
and from the boundedness of $\rho(h)$ and $\rho(h)a(h)$, the sum of all spatial flux errors does not
exceed
\[
\frac CL\iint\varphi_L^{k-1}\left(|E_{ij}|+|\partial_tu|+u^p+\frac{|\nabla u|^2}{u}\right)|\nabla u|,
\]
where $C$ depends only on $n,p$, on $\Gamma$, on $k$ and on the derivative bounds of the fixed
cutoffs $\chi,\eta$: $\rho\le1$ and $\sup_{h\ge0}|a(h)|<\infty$ control the coefficients, while
$\Gamma=\Gamma(n,p)$ and $k=k(p)$.
Denote the four quantities in the bracket by
\begin{equation}\label{eq:6.3b}
v_1=|E_{ij}|,\qquad v_2=|\partial_tu|,\qquad v_3=u^p,\qquad
v_4=\frac{|\nabla u|^2}{u},
\end{equation}
and apply to each term Young's inequality
$\dfrac CL\varphi_L^{k-1}v_j|\nabla u|
\le\varepsilon\varphi_L^kv_j^2+\dfrac{C^2}{4\varepsilon}L^{-2}\varphi_L^{k-2}|\nabla u|^2$;
when the four inequalities are added, the sum of squares on the right is exactly the integrand of
\eqref{eq:6.3}, $\sum_{j=1}^4v_j^2=|E_{ij}|^2+(\partial_tu)^2+u^{2p}+\dfrac{|\nabla u|^4}{u^2}$, so
\begin{equation}\label{eq:6.3c}
\sum_{j=1}^4\frac CL\iint\varphi_L^{k-1}v_j|\nabla u|
\le\varepsilon I_L+\frac{C^2}{\varepsilon}L^{-2}\iint\varphi_L^{k-2}|\nabla u|^2 .
\end{equation}
Taking $\varepsilon=\dfrac{c_0}{2}=\dfrac{\rho(0)\mu}{8}$ (here $c_0=\rho(0)\mu/4$ is the coercivity
constant defined after \eqref{eq:5.11}, and $\mu\le1$, so $\varepsilon\le1/8$), we obtain the estimate
for the spatial errors
\begin{equation}\label{eq:6.3d}
\sum_{j=1}^4\frac CL\iint\varphi_L^{k-1}v_j|\nabla u|
\le\frac{c_0}{2}I_L+\frac{2C^2}{c_0}L^{-2}\iint\varphi_L^{k-2}|\nabla u|^2 .
\end{equation}
For instance, the splitting of the tensor term is
\[
CL^{-1}\varphi_L^{k-1}|E_{ij}||\nabla u|
\le\varepsilon\varphi_L^k|E_{ij}|^2+C_\varepsilon L^{-2}\varphi_L^{k-2}|\nabla u|^2;
\]
the remaining three terms are split in the same way, that is, $j=2,3,4$ above.

The time density must first be combined before absolute values are taken.
By the equation,
\[
\frac{\Gamma}{p+1}\bigl[\partial_t(u\partial_tu)-\partial_t(u\Delta_gu)\bigr]
=\frac{\Gamma}{p+1}\partial_t(u^{p+1}).
\]
Hence, after integration by parts in time, the total error is exactly
\[
-\frac{k\Gamma}{p+1}\iint\varphi_L^{k-1}(\partial_t\varphi_L)u^{p+1}
+\frac{k\Gamma}{2}\iint\varphi_L^{k-1}(\partial_t\varphi_L)|\nabla u|^2.
\]
Using \eqref{eq:6.1} and $0\le\varphi_L\le1$ and absorbing the spatial errors, we obtain
\begin{equation}\label{eq:6.4}
I_L\le CL^{-2}\iint\varphi_L^{k-2}\bigl(|\nabla u|^2+u^{p+1}\bigr).
\end{equation}
The space-time support is compact, so no boundary term at infinity and no time-endpoint term is left
over.
We record the bookkeeping of the two rounds of absorption. After multiplying \eqref{eq:5.13} by
$\varphi_L^k$ and integrating, the left-hand side is $c_0I_L$, not $I_L$; \eqref{eq:6.3d} removes
$\frac{c_0}{2}I_L$ with $\varepsilon=\frac{c_0}{2}$, and it is the division of the remaining
inequality by $\frac{c_0}{2}$ (the factor being absorbed into $C$) that produces \eqref{eq:6.4} with
$I_L$ on the left.
Afterwards \eqref{eq:6.5} and \eqref{eq:6.6} take $\varepsilon=\frac{c_0}{4}$ each; the quantities
they absorb, $\varphi_L^k\frac{|\nabla u|^4}{u^2}$ and $\varphi_L^ku^{2p}$, are two distinct
nonnegative summands of the integrand of $I_L$, so their sum does not exceed that integrand and
together they consume at most $\frac{c_0}{4}I_L$, not
$\frac{c_0}{4}I_L+\frac{c_0}{4}I_L=\frac{c_0}{2}I_L$.
Hence the left-hand side of \eqref{eq:6.4} retains the coefficient
$1-\frac{c_0}{4}\ge\frac{15}{16}>0$ (as $c_0=\rho(0)\mu/4\le\frac14$), and both rounds of absorption
are legitimate.

\subsection{The final estimate}

We continue to apply Young's inequality pointwise (both absorption parameters being
$\varepsilon=\frac{c_0}{4}$):
\begin{align}
CL^{-2}\varphi_L^{k-2}|\nabla u|^2
&\le\varepsilon\varphi_L^k\frac{|\nabla u|^4}{u^2}
+C_\varepsilon L^{-4}\varphi_L^{k-4}u^2,\label{eq:6.5}\\
CL^{-2}\varphi_L^{k-2}u^{p+1}
&\le\varepsilon\varphi_L^k u^{2p}+C_\varepsilon L^{-4}\varphi_L^{k-4}u^2.\label{eq:6.6}
\end{align}
Split the two expressions as $\varphi_L^{k/2}|\nabla u|^2/u$ and $\varphi_L^{k/2}u^p$ respectively,
and multiply by the common factor $L^{-2}\varphi_L^{k/2-2}u$.
Since $k>4$, these powers have no singularities.
After absorption,
\begin{equation}\label{eq:6.7}
I_L\le CL^{-4}\iint_{Q_{2L}}\varphi_L^{k-4}u^2.
\end{equation}
Since $k\ge4p/(p-1)$, we have $k-4-k/p\ge0$.
In the finite cylinder $Q_{2L}$, H\"older's inequality together with \eqref{eq:6.2} gives
\[
\begin{aligned}
\iint_{Q_{2L}}\varphi_L^{k-4}u^2
&=\iint_{Q_{2L}}(\varphi_L^ku^{2p})^{1/p}\varphi_L^{k-4-k/p}\\
&\le\left(\iint_{Q_{2L}}\varphi_L^ku^{2p}\right)^{1/p}|Q_{2L}|^{(p-1)/p}\\
&\le I_L^{1/p}(C_nL^{n+2})^{(p-1)/p}.
\end{aligned}
\]
Even when the remaining exponent is exactly zero, the constant $1$ is integrated only over $Q_{2L}$,
not over the whole space-time.
Substituting into \eqref{eq:6.7}, if $I_L>0$ we divide by $I_L^{1/p}$ and then take the
$p/(p-1)$-th power; if $I_L=0$ the estimate already holds.
Hence
\begin{equation}\label{eq:6.8}
I_L\le CL^{n+2-\frac{4p}{p-1}}
=CL^{-\frac{n+2-(n-2)p}{p-1}}.
\end{equation}
Fix a nonempty compact space-time cylinder $K$ of positive volume.
For $L$ sufficiently large, $\varphi_L=1$ on $K$, so
\[
0<\iint_Ku^{2p}\dd V_g\,\dd t\le I_L\longrightarrow0,
\]
a contradiction, which proves Theorem~\ref{thm:main}.

The computation above is carried out first for smooth positive solutions; the case of a general
$C_{\mathrm{loc}}^{2,1}$ positive solution is covered by Lemma~\ref{lem:regularity}, whose proof at the
same time shows that the identities used hold in the distributional sense and that all integrals need
only compactly supported test functions.\qed

\appendix
\section{Algebraic certification of positivity}
\label{sec:appendix-algebra}

This appendix gives the algebraic proof of Lemma~\ref{lem:positive}; local coordinates are introduced
in the appendix only for the polynomial verification, and the hypotheses of the theorem are not
changed.
The verifications below have been rebuilt independently from the original combination coefficients and
their derivatives by the accompanying \texttt{Fujita\_All\_Calculations.wl}, and the results
described below have been recomputed from it.
Exact computation in Mathematica 14.3 confirmed the number of coefficients, the minimum coefficient,
the pure vertex terms and the inverse transformation of the homogenization.
Appendix~\ref{sec:mathematica} describes how to run the code and indexes the formulas.

\subsection{The two-dimensional low-exponent range}

For $n=2$ and $1<p\le2$ we have $\rho(h)=1$ and $a(h)=-1/(p+1)$.
Substituting directly into \eqref{eq:5.3}--\eqref{eq:5.5}, for an arbitrary test vector $(v_1,v_2)$
we obtain
\begin{align*}
 (v_1,v_2)A(h)\begin{pmatrix}v_1\\v_2\end{pmatrix}
 &=2v_1^2+\frac{p-2}{2}\frac{h}{1+h}v_1v_2\\
 &\quad+\left(\frac{1}{(p+1)(1+h)}
       +\frac12\frac{h^2}{(1+h)^2}\right)v_2^2.
\end{align*}
Since $|p-2|\le1$,
\[
 \left|\frac{p-2}{2}\frac{h}{1+h}v_1v_2\right|
 \le v_1^2+\frac1{16}\frac{h^2}{(1+h)^2}v_2^2.
\]
Also $1/(p+1)\ge1/3$ and $1/2-1/16\ge1/3$, hence
\[
 (v_1,v_2)A(h)\begin{pmatrix}v_1\\v_2\end{pmatrix}
 \ge v_1^2+\frac{1+h^2}{3(1+h)^2}v_2^2
 \ge\frac16(v_1^2+v_2^2).
\]
This gives a uniform positivity including $h=0$ and $h=\infty$.

\subsection{Nonnegative coordinates}

Only in this appendix, set
\begin{equation}
\begin{gathered}
 r=\left(1+\frac{p+1}{2}h\right)^{-1},\qquad
 z=r^{P},\\
 \xi=1-z,\qquad \upsilon=z-r.
\end{gathered}
\label{eq:A.1}
\end{equation}
Since $p>1$ and the subcritical condition holds,
\[
 0<P<1.
\]
Hence $0\le r\le z\le1$, and
$\xi,\upsilon,r\ge0$, $\xi+\upsilon+r=1$.
We shall prove positivity on the whole closed triangle; the actual ratio corresponds to only one curve
in it.

If a polynomial $F(n,q,z,r)$ has total degree at most $m$ in $z,r$, define the homogenization
\[
 \mathcal H_mF=(\xi+\upsilon+r)^m
 F\left(n,q,\frac{\upsilon+r}{\xi+\upsilon+r},
                \frac{r}{\xi+\upsilon+r}\right).
\]
This is equivalent to the term-by-term substitution
\[
 c\,n^iq^jz^kr^{\ell}
 \longmapsto
 c\,n^iq^j(\upsilon+r)^kr^{\ell}
 (\xi+\upsilon+r)^{m-k-\ell}.
\]
Here the last variable of \(F\) (the original \(r\)) is still denoted by \(r\): by the formula
above, $z$ is replaced by $\frac{\upsilon+r}{\xi+\upsilon+r}$ and \(r\) by
$\frac{r}{\xi+\upsilon+r}$, and on the simplex \(\xi+\upsilon+r=1\) the latter returns exactly to the
original \(r\).

\subsection{The high-exponent range}

For $n=2$ and $p\ge2$, let $p=q+2$ with $q\ge0$.
For $n\ge3$ and $1+2/n\le p<(n+2)/(n-2)$, set
\[
 q=\frac{np-(n+2)}{2pP}\ge0,
 \qquad
 p=\frac{(n+2)(q+2)}{2n+(n-2)q}.
\]
The latter inverse transformation also gives exactly $p=q+2$ when $n=2$.

In order to write the numerator of the determinant in a form that can be checked term by term, we
first group the symbols according to their role:
\begin{center}
\small
\renewcommand{\arraystretch}{1.2}
\begin{tabular}{>{\raggedright\arraybackslash}p{0.21\textwidth}>{\raggedright\arraybackslash}p{0.25\textwidth}>{\raggedright\arraybackslash}p{0.42\textwidth}}
\hline
Group & Symbol & Role\\
\hline
Denominator blocks & $K,H,\Lambda,V,\Omega,d$ & nonnegative factors on the region of certification\\
Matrix-entry numerators & $\Pi_{11},\Pi_{12},\Pi_{22}$ & the numerators of $A_{11},A_{12},A_{22}$ after clearing denominators\\
Auxiliary blocks & $\Phi,a_*,o_*,L_*,J_*$ & intermediate quantities entering $\Pi_{11},\Pi_{12},\Pi_{22}$ below\\
Determinant numerator & $N_+$ & $2nV^2\Pi_{11}\Pi_{22}-\Lambda^2\Pi_{12}^2$\\
\hline
\end{tabular}
\end{center}
The starred quantities in the table are only auxiliary polynomials, not the combination
coefficient \(a(h)\) of the main text.
All these blocks are polynomials in $n,q,z,r$ and are not new assumptions:
\begin{align*}
 K&=2n+(n-2)q,& H&=n(q+2)+2,& \Lambda&=1-r,\\
 V&=1+(n-1)(q+2)z,&
 \Omega&=2(q+1)+(n-1)(q+2)^2z,\\
 \Phi&=(n^2-2n+2)(q+2)-4,& d&=Hr+K\Lambda,\\
 a_*&=\Phi-4(n-1)V,& o_*&=(n-1)(q+2)qz.
\end{align*}
We define further
\begin{align*}
 L_*&=(n-1)\Phi\,z\,\Omega+a_*V\,o_*,\\
 \Pi_{11}&=n\Omega+2(n-1)\Lambda\,o_*,\\
 J_*&=2Hr+n(8+2q)\Lambda,\\
 \Pi_{12}&=2(q+2)(n-1)nV^2\Omega+na_*V\Omega+nL_*
       -(n-1)V^2o_*J_*,\\
 \Pi_{22}&=8(n-1)^2n(q+2)\Lambda^2V^2\Omega\\
 &\quad+a_*V\Omega\{n[(n+2)(q+2)\Lambda-Hr]-\Lambda\,J_*\}-L_*\,\Lambda\,J_*.
\end{align*}
Substituting the derivatives of the combination coefficients for the original exponent $p$ into the
matrix of the main text and clearing denominators gives exactly
\[
 A_{11}(h)=\frac{\Pi_{11}}{(n-1)\Omega},\qquad
 A_{12}(h)=\frac{\Lambda\Pi_{12}}{2(n-1)nV^2\Omega\,d},\qquad
 A_{22}(h)=\frac{\Pi_{22}}{2(n-1)nV^2\Omega\,d^2}.
\]
Hence we define the determinant numerator
\begin{equation}
 N_+=2nV^2\Pi_{11}\Pi_{22}-\Lambda^2\Pi_{12}^2,\qquad
 \det A(h)=\frac{N_+}{4(n-1)^2n^2V^4\Omega^2 d^2}.
 \label{eq:A.2}
\end{equation}
In the region of certification $K,H,V,\Omega,d$ are all strictly positive, so it suffices to prove $N_+>0$.

All coefficient counts below are made in the homogenized coordinates $(\xi,\upsilon,r)$ of
\eqref{eq:A.1}: for $n=2$ we fix $n=2$, while for $n\ge3$ we retain $N=n-3$.
``The number of nonzero coefficients'' and ``the minimum coefficient'' mean respectively the number
of nonzero monomials in the expansion and the minimum of their coefficients; the vertex terms are
taken at $q=0$ (and additionally $N=0$ when $n\ge3$).

For $n=2$, the exact expansion of $\mathcal H_{10}N_+(2,q,z,r)$ has $601$ nonzero coefficients, all
positive integers, with minimum coefficient $64$.
The three pure vertex terms, which contain no $q$, give
\[
 \mathcal H_{10}N_+(2,q,z,r)
 \ge1024\xi^{10}+746496\upsilon^{10}+1119744r^{10}>0.
\]
For $n\ge3$, we use the nonnegative dimensional coordinate $N=n-3$.
The exact expansion of $\left.\mathcal H_{10}N_+\right|_{n=N+3}$ has $7255$ nonzero coefficients, all
positive integers, with minimum coefficient $4$, and
\[
 \left.\mathcal H_{10}N_+\right|_{n=N+3}
 \ge11664\xi^{10}+155552400\upsilon^{10}+183600000r^{10}>0.
\]
Since at least one vertex coordinate is positive on the triangle, these inequalities cover the
boundary as well, in particular $h=0$ and $h=\infty$.
Hence, by the symbolic verifications above, the determinant is strictly positive throughout the
high-exponent range.

\subsection{The high-dimensional low-exponent range}

Now let $n\ge3$ and $1<p<1+2/n$.
Then $\rho(h)=1$, but $a'(h)$ is in general nonzero.
We use the other nonnegative coordinate
\[
 q=\frac{(n+2)(p-1)}{2(n+2-np)}>0,
 \qquad
 p=\frac{(n+2)(1+2q)}{n+2+2nq}.
\]
Let
\begin{align*}
 V_0&=1+q+(n-1)(1+2q)z,\\
 d_0&=[n(1+2q)+2(1+q)]r+(n+2+2nq)(1-r).
\end{align*}
Substituting this $p$ and $h=2(1-r)/[(p+1)r]$ into the matrix of the main text, we define
\[
 N_0=4(n-1)^2V_0^4d_0^2(A_{11}A_{22}-A_{12}^2).
\]
After clearing denominators, $N_0$ is a polynomial with integer coefficients, of total degree $6$ in
$(z,r)$.
Put
\[
 F_0=\left.\mathcal H_6N_0\right|_{n=N+3}.
\]
The exact expansion has $1498$ nonzero coefficients, $14$ of which are negative, so one cannot
assert directly that all coefficients are positive (the counts and the minimum coefficient follow the
same convention as above).
Extracting the explicit nonnegative square block
\[
 G=N^6r^4(q+1)(2q+1)^4(r-\xi)^2
       (2Nq+N+20q+4)\ge0,
\]
and expanding exactly the difference $R_0=F_0-G$, we find $1484$ nonzero coefficients, all positive
integers, the smallest being $1$.
Its pure vertex terms give
\[
 F_0=G+R_0\ge225\xi^6+17669\upsilon^6+18630r^6>0.
\]
Since the denominator of the determinant is strictly positive, $\det A(h)>0$ in the low-exponent
range as well.

At this point, the two ranges in two dimensions cover all $p>1$, and the two ranges in higher
dimensions cover all $1<p<(n+2)/(n-2)$, the junction point being already included in the
high-exponent range.
Together with $A_{11}\ge n/(n-1)>0$, continuity at the endpoints and compactness, this completes the
proof of Lemma~\ref{lem:positive}.

\subsection{Exact verification}

The accompanying code carries out the following verifications by exact symbolic computation:
\begin{enumerate}
 \item it rebuilds all six coefficients of \eqref{eq:5.2} from the unexpanded spatial combinations
       and from the five remainder terms involving derivatives of the coefficients, and checks the
       decay exponent at the end;
 \item it rebuilds the high-exponent matrix independently from the derivatives of the combination
       coefficients for the original exponent $p$, and verifies the clearing-of-denominators
       identities in \eqref{eq:A.2};
 \item it generates the $601$, $7255$ and $1484$ positive integer coefficients listed above, and
       checks the number of coefficients, their minimum and the three pure vertex terms;
 \item it applies the inverse transformation $\xi=1-z$, $\upsilon=z-r$, $N=n-3$ (with \(r\) kept
       unchanged; the identity $r=1-\xi-\upsilon$ on the simplex is a relation, not a further
       substitution) to the homogenized result, and recovers exactly the original determinant
       numerator.
\end{enumerate}

The code also checks the inverse transformation of the parameters, the strict positivity of the
various denominators, the continuity of the extension at the junction and at both ends, and verifies
that the $14$ negative monomials occurring in the low-exponent range all disappear exactly in
$F_0-G$.

\section{Index of the code and the formulas}
\label{sec:mathematica}

The supplementary material accompanying this paper contains the following files:
\begin{itemize}[leftmargin=2em]
\item the self-contained notebook \texttt{Fujita\_All\_Calculations.nb};
\item the complete script \texttt{Fujita\_All\_Calculations.wl};
\item the command-line entry point \texttt{RunAll.wls}.
\end{itemize}
The notebook is organized as ``establish the rules, expand and collect, verify exactly, actual
output'', and can be run from beginning to end in Mathematica through
\texttt{Evaluation > Evaluate Notebook}; it retains the actual output of this native kernel session.
The script can also be loaded through
\texttt{Get[file, CharacterEncoding -> "UTF-8"]}.

\begin{center}
\small
\renewcommand{\arraystretch}{1.2}
\begin{tabular}{>{\raggedright\arraybackslash}p{0.23\textwidth}>{\raggedright\arraybackslash}p{0.64\textwidth}}
\hline
Computation module & Corresponding content\\
\hline
Tensor identities & \eqref{eq:2.1}--\eqref{eq:3.8}; the trace-free decomposition, the divergence, the gradient of the ratio, the spatial combinations and the time product rule; the five remainder terms involving derivatives of the coefficients in \eqref{eq:4.8}--\eqref{eq:4.10}.\\
Combination coefficients and spatial matrix & \eqref{eq:4.1}--\eqref{eq:4.7}; the derivatives of the combination coefficients, their endpoint values and bounds; independent reconstruction of all the coefficients of \eqref{eq:5.2}, of the zero-gradient expression and of the far-field limits.\\
Full-parameter verification & the two-dimensional completion of squares of Appendix~A, the parameter transformations, the clearing of denominators, the homogenization, all coefficients and vertex terms, the nonnegative square block and the inverse transformation.\\
Absorption and truncation & the Young absorption and the coercivity constant in \eqref{eq:5.9}--\eqref{eq:5.13}; the flux estimates, the cutoff powers, the H\"older balancing and the final decay exponent in \eqref{eq:6.1}--\eqref{eq:6.8}.\\
\hline
\end{tabular}
\end{center}

The present run used the native Mathematica 14.3 kernel; the four computation modules passed $25$,
$47$, $64$ and $51$ checks respectively, $187$ in total, all of them.
Each check together with the native output is stored in the accompanying computation files and run
results.
The checks here concern recomputable algebra and exponent arithmetic; the commutation of covariant
derivatives for a fixed metric, the local regularity, the integration by parts with compact support
and the volume comparison remain geometric and analytic facts used explicitly in the main text.

\section*{Acknowledgments}
Tian Wu was supported by the National Natural Science Foundation of China
(Grant No. 12601391) and the Fundamental Research Funds for the Central Universities (Grant No.
WK0010250106), and the Open
Research Fund of Hubei Key Laboratory of Mathematical Sciences(Grant No. MPL2026ORG005).

\section*{Use of artificial intelligence}

Artificial-intelligence (AI) tools were used in the research and writing of this paper,
primarily to discuss candidate identities, to assist in writing and debugging the
symbolic-computation scripts, and to organize the presentation of the proof.
All content generated or modified by the AI tools was reviewed by the authors, and the key
algebraic steps were separately verified with Mathematica and SymPy.
The AI tools are not listed as authors and bear no responsibility for the content;
the authors are responsible for the mathematical arguments, the computations and the
conclusions of this paper.

The authors state no conflict of interest.

\end{document}